\documentclass[11pt,reqno]{amsart}
\usepackage[margin=1.1in]{geometry}
\usepackage{amsmath,amssymb,amsthm}
\usepackage[expansion=false]{microtype}
\usepackage[hidelinks]{hyperref}

\theoremstyle{plain}
\newtheorem{theorem}{Theorem}[section]
\newtheorem{proposition}[theorem]{Proposition}
\newtheorem{corollary}[theorem]{Corollary}
\newtheorem{lemma}[theorem]{Lemma}
\theoremstyle{remark}
\newtheorem{remark}[theorem]{Remark}
\numberwithin{equation}{section}

\DeclareMathOperator{\rk}{rk}
\DeclareMathOperator{\im}{im}
\DeclareMathOperator{\pd}{pd}
\DeclareMathOperator{\Hom}{Hom}
\DeclareMathOperator{\Ext}{Ext}
\DeclareMathOperator{\Pic}{Pic}
\newcommand{\OO}{\mathcal{O}}
\newcommand{\mm}{\mathfrak{m}}
\newcommand{\PP}{\mathbb{P}}
\newcommand{\CC}{\Bbbk}
\newcommand{\ZZ}{\mathbb{Z}}
\newcommand{\cS}{\mathfrak{S}}

\title[Stability of syzygy bundles on surfaces]{Stability of syzygy bundles of Gieseker stable sheaves on surfaces}
\author{Soham Mondal}
\address{Department of Mathematics, Indian Institute of Science Education and Research Berhampur, Odisha, India}
\email{getsoham1@gmail.com}
\date{}

\begin{document}

\begin{abstract}
Let $X$ be a smooth projective surface over an algebraically closed field of arbitrary characteristic. Let $H$ be ample and let $E$ be a nonzero torsion-free sheaf on $X$. We prove that $E$ is Gieseker stable if and only if the syzygy bundle of $E(mH)$ is slope stable for all sufficiently large $m$. The same holds for semistability. One bound works for all Gieseker semistable sheaves with a fixed Hilbert polynomial. This gives a finite morphism between projective moduli spaces. Its restriction to the stable locus is a closed immersion into the slope-stable locus. We also construct globally generated, simple, slope-semistable bundles whose syzygy bundles are unstable after every nonnegative twist.
\end{abstract}

\maketitle

\section{Introduction}

Throughout, $\CC$ is an algebraically closed field of arbitrary characteristic. Varieties are integral and defined over $\CC$ unless otherwise stated. Let $(X,H)$ be a smooth projective variety of dimension $d\ge 2$ with an ample Cartier divisor $H$. Let $G$ be a globally generated coherent sheaf on $X$. The \emph{syzygy sheaf} (or \emph{kernel sheaf}) $M_G$ of $G$ is the kernel in the evaluation sequence
\begin{equation}\label{eq:def}
0 \longrightarrow M_G \longrightarrow H^0(X,G)\otimes\OO_X \longrightarrow G \longrightarrow 0 .
\end{equation}
If $d=2$ and $G$ is torsion-free, then $G$ has depth at least $1$ at every closed point $x$. The Auslander--Buchsbaum formula gives $\pd_{\OO_{X,x}}(G_x)\le 1$. So $M_G$ is locally free, and we call it the \emph{syzygy bundle} of $G$.

We write $E(m)=E\otimes\OO_X(mH)$. For a nonzero torsion-free sheaf $F$ we use the slope and the reduced Hilbert polynomial
\[
\mu_H(F)=\frac{c_1(F)\cdot H^{d-1}}{\rk F},\qquad p_H(F,t)=\frac{\chi(F(t))}{\rk F}.
\]
We compare polynomials by their values for $t\gg 0$. To test slope stability or semistability, we consider subsheaves of positive rank strictly smaller than that of the sheaf. Recall that
\[
\mu_H\text{-stable}\;\Rightarrow\;\text{Gieseker stable}\;\Rightarrow\;\text{Gieseker semistable}\;\Rightarrow\;\mu_H\text{-semistable}.
\]

Syzygy bundles are used in the study of normal generation \cite{Bu} and of Koszul cohomology \cite{EL}. A basic question is the following.

\begin{quote}
\emph{If $E$ is stable, is $M_{E(m)}$ stable for all large $m$?}
\end{quote}

The aim of this paper is to answer this question on surfaces, for sheaves of every rank.

\subsection*{Main results}

Our first result says exactly when $M_{E(m)}$ is stable for large $m$.

\begin{theorem}\label{thm:main}
Let $(X,H)$ be a smooth projective surface with $H$ ample, and let $E$ be a nonzero torsion-free sheaf on $X$.
\begin{enumerate}
\item[\textup{(1)}] $E$ is Gieseker $H$-stable if and only if $M_{E(m)}$ is $\mu_H$-stable for all $m\gg 0$.
\item[\textup{(2)}] $E$ is Gieseker $H$-semistable if and only if $M_{E(m)}$ is $\mu_H$-semistable for all $m\gg 0$.
\end{enumerate}
Fix $(X,H)$ and a Hilbert polynomial $P$. There is an integer $m_0$ such that for every Gieseker semistable $E$ with polynomial $P$ and every $m\ge m_0$, the sheaf $E(m)$ is globally generated and $M_{E(m)}$ is slope semistable. If $E$ is Gieseker stable, then $M_{E(m)}$ is slope stable in the same range.
\end{theorem}

We need a common bound on $m$ to define the morphism in Theorem~\ref{thm:moduli}. The distinction between the two notions of stability matters here. Remark~\ref{rem:notmu} gives a Gieseker stable sheaf that fails to be slope stable. The next examples show that even a simple slope-semistable bundle can have an unstable syzygy bundle for every $m\ge0$.

\begin{proposition}\label{prop:examples}
Let $d\ge 2$, let $X=(\PP^1)^d$, and let $H=\OO(1,\dots,1)$.
\begin{enumerate}
\item[\textup{(1)}] There is a globally generated $\mu_H$-polystable bundle $E_1$ of rank $2$ on $X$ such that, for every $m\ge 0$, $M_{E_1(m)}$ is not $\mu_H$-semistable.
\item[\textup{(2)}] There is a family, parametrised by $\PP^2$, of pairwise non-isomorphic globally generated bundles $E_2$ of rank $2$ on $X$ with the following properties. Each $E_2$ is $\mu_H$-semistable and simple, hence indecomposable. But for every $m\ge 0$, $M_{E_2(m)}$ is not $\mu_H$-semistable.
\end{enumerate}
\end{proposition}

\begin{remark}
Misra and Ray \cite[Theorem~1.4]{MR} state the following. If $H$ is very ample on a smooth complex projective surface and $E$ is a globally generated $\mu_H$-semistable bundle, then $M_{E(m)}$ is $\mu_H$-stable for $m\gg 0$. This statement is also quoted in \cite[p.~2]{Mi}. As stated, it is not correct.

The simplest counterexample is $E=\OO_X\oplus\OO_X$. For every $m\ge 1$ we have
$M_{E(m)}\cong M_{\OO_X(mH)}\oplus M_{\OO_X(mH)}$. Each summand is a nonzero
proper subbundle with the same slope as $M_{E(m)}$. So $M_{E(m)}$ is not
$\mu_H$-stable. For $m\gg 0$ it is still $\mu_H$-semistable, because
$M_{\OO_X(mH)}$ is $\mu_H$-stable by \cite[Theorem~A]{ELM}. Proposition~\ref{prop:examples} with $d=2$ shows that semistability can fail too. A concrete case is $E=\OO(2,0)\oplus\OO(1,1)$ on $\PP^1\times\PP^1$.

Remark~\ref{rem:gap} explains why a numerical condition in the preprint proof of \cite{MR} fails in rank at least two.
\end{remark}

Fix a Hilbert polynomial $P$ of positive rank on the surface $X$. Let $M_H(P)$ denote the projective moduli scheme of Gieseker $H$-semistable torsion-free sheaves with this polynomial, and let $M_H^s(P)$ and $M_H^{\mu\text{-}s}(P)$ denote the Gieseker stable and slope stable open loci. Put
\begin{equation}\label{eq:vm}
 P_m(t)=P(m)\chi(\OO_X(tH))-P(m+t).
\end{equation}
This is the Hilbert polynomial of $M_{E(m)}$ when $E$ has polynomial $P$ and $E(m)$ is globally generated without higher cohomology.

\begin{theorem}\label{thm:moduli}
Let $(X,H)$ be a smooth projective surface with $H$ ample, and let $P$ be as above. There is an integer $m_1=m_1(X,H,P)$ such that for every $m\ge m_1$ the rule $E\mapsto M_{E(m)}$ defines a finite morphism
\[
\overline{\Phi}_m\colon M_H(P)\longrightarrow M_H(P_m)
\]
which is injective on closed points. The inverse image of $M_H^{\mu\text{-}s}(P_m)$ is $M_H^s(P)$, and the restriction
\[
\Phi_m\colon M_H^s(P)\longrightarrow M_H^{\mu\text{-}s}(P_m)
\]
is a closed immersion.
\end{theorem}

Thus, for $m\gg0$, the image of $M_H^s(P)$ is closed in $M_H^{\mu\text{-}s}(P_m)$. Every point of this image represents a vector bundle, even when the original sheaf is not locally free.

The main step in the proof of Theorem~\ref{thm:main} works in every dimension. It says that stability on $X$ follows from semistability on hypersurfaces.

\begin{theorem}\label{thm:reduction}
Let $(X,H)$ be a smooth projective variety of dimension $d\ge 2$ with $H$ ample. Let $E$ be a Gieseker $H$-stable torsion-free sheaf on $X$. Let $n$ be a large integer satisfying the conditions \textup{(C1)} and \textup{(C2)} of Section~\ref{sec:prelim}. Then there is an integer $a_1$ with the following property.

Let $a\ge a_1$. Assume that for a general point $x\in X$ there is a Zariski dense subset $D_x$ of the linear system $|aH-x|$ of divisors in $|aH|$ through $x$, such that every $Y\in D_x$ is smooth and $M_{E(n+a)|_Y}$ is $\mu_{H|_Y}$-semistable. Then $M_{E(n+a)}$ is $\mu_H$-stable on $X$.
\end{theorem}

The condition on $x$ must hold on a nonempty open subset of $X$. This subset may depend on $a$. We give a higher-dimensional example in Remark~\ref{rem:higher}.

The difficulty is that different divisors through $x$ can give different subspaces of $H^0(X,E(n))$. We choose one divisor for which the relevant map has maximal rank. Lemma~\ref{lem:linear} then lets us use this one subspace to estimate the products for every divisor through $x$.

\subsection*{Earlier work}

\emph{Curves.} Butler \cite[Theorem~1.2]{Bu} proved that on a smooth curve of genus $g\ge2$ the bundle $M_E$ is semistable if $E$ is semistable of slope at least $2g$. We give a characteristic-free proof of the range needed here in Lemma~\ref{lem:curve}.

\emph{Rank one.} Ein, Lazarsfeld and Mustopa \cite[Theorem~A]{ELM} proved that on a surface $M_{P+mH}$ is $\mu_H$-stable for $m\gg 0$, where $P$ is any divisor. For multiples of an ample class that generates $\Pic(X)$, they proved this in every dimension $d\ge 2$ \cite[Proposition~C]{ELM}. They conjectured the general case \cite[Conjecture~2.6]{ELM}. Rekuski \cite[Theorem~4.3 and Corollary~4.4]{Re1} proved the result for very ample $H$ with an explicit bound. His result covers torsion-free sheaves of rank one in every dimension $d\ge 2$, for $H$ very ample. There are also results for special classes of varieties. Caucci and Lahoz \cite{CL} treated sufficiently ample line bundles on abelian varieties. Jiang and Ren \cite{JR} and Sarkar \cite{Sa} treated many varieties of Picard number one, and \cite{JR} also treats hyperk\"ahler varieties.

\emph{Higher rank.} Let $H$ be very ample and let $E$ be a $\mu_H$-stable bundle on a surface. Basu and Pal \cite[Theorem~1.1]{BP} stated that there is a large $m$ such that $M_{E(m)}$ is $\mu_H$-stable. This statement follows from Theorem~\ref{thm:main}. Our proof also addresses certain difficulties in the argument of \cite{BP}, which are
discussed in Remark~\ref{rem:BP}. Rekuski \cite{Re2} studied Gieseker stable sheaves on del Pezzo surfaces with the help of Bridgeland stability.  For Ulrich bundles see Mir\'o-Roig \cite{Mr} and the preprint \cite{Mo}.

\emph{Moduli.} Fantechi and Mir\'o-Roig \cite{FM1,FM2} studied moduli of generalized syzygy bundles. They work with pairs $(F,W)$, where $F$ is a simple vector bundle and $W\subset H^0(F)$ is a generating subspace, and they obtain locally closed embeddings into moduli spaces of simple sheaves. Theorem~\ref{thm:moduli} is different in two ways. It allows sheaves that are not locally free, and it gives a finite morphism between projective moduli spaces of semistable sheaves, with a closed immersion on the stable part.

\subsection*{Idea of the proof}

The general plan, namely to restrict to a curve through a general point and to
use Butler's theorem, goes back to \cite{ELM} and was used for higher rank in
\cite{BP}. The new part is the way we compare different curves
(Lemma~\ref{lem:linear}) and the use of Gieseker stability in the last step.

We explain the proof that $M_{E(m)}$ is stable when $E$ is Gieseker stable. We fix a large $n$ and write $m=n+a$. Put $r=\rk E$, $V=H^0(X,E(n))$ and $N=\dim V$. Suppose that $F\subset M=M_{E(m)}$ destabilises $M$, and let $\theta=\rk F/\rk M$. Let $x\in X$ be a general point.

First we restrict to a smooth divisor $Y=Z(s)$ in $|aH-x|$. If $M_{E(m)|_Y}$ is semistable, then a slope computation shows that the space
\[
K_s=\{\varphi\in V:\ s\varphi\in F|_x\}
\]
has dimension at least $\theta N$. Here $F|_x$ is the fibre of $F$ at $x$. We view it as a subspace of $M|_x=H^0(X,E(m)\otimes\mm_x)$.

Now we need to compare different sections $s$. We do this with a short lemma in linear algebra (Lemma~\ref{lem:linear}). Choose $s_0$ defining a smooth divisor with semistable kernel such that the map $V\to M|_x/F|_x$, $\varphi\mapsto s_0\varphi$, has the largest possible rank, and put $W=K_{s_0}$. The lemma says that $s\varphi\in F|_x+s_0V$ for \emph{all} $s$ and all $\varphi\in W$. So, up to a space of dimension at most $N$, all products $s\varphi$ lie in $F|_x$. Let $G\subset E(n)$ be the subsheaf generated by $W$. We get
\[
\theta\ \ge\ \frac{\rk G}{\rk E}-\frac{C}{a}
\]
with a constant $C$. On the other hand, $\theta N\le\dim W\le h^0(X,G)$. If $G$ is proper, the strict numerical criterion for Gieseker stability gives a gap of at least $1/(rN)$. If $G=E(n)$, integrality forces $W=V$ for large $a$, and multiplication then gives $F|_x=M|_x$. Both cases contradict destabilisation.

On a surface, $Y$ is a curve. The semistability of $M_{E(m)|_Y}$ then follows from the restriction theorem of Langer and from the theorem of Butler.

\subsection*{Plan of the paper}
Section~\ref{sec:prelim} contains three lemmas. Section~\ref{sec:reduction} proves Theorem~\ref{thm:reduction}. Section~\ref{sec:surfaces} proves Theorem~\ref{thm:main} and Proposition~\ref{prop:examples}. Section~\ref{sec:moduli} proves Theorem~\ref{thm:moduli}. Section~\ref{sec:remarks} contains remarks and an open question.

\section{Three lemmas}\label{sec:prelim}
In this section $(X,H)$ is a smooth projective variety of dimension $d\ge 2$ with $H$ ample.
\subsection{Set-up}\label{subsec:setup}
Fix a polynomial $p$ and an integer $\rho\ge 1$. Let $\cS$ be the set of isomorphism classes of Gieseker $H$-stable torsion-free sheaves $E$ on $X$ with $p_H(E,t)=p(t)$ and $\rk E\le\rho$. Choose $q>0$ so that $qH$ is very ample. With respect to $qH$, only finitely many Hilbert polynomials $rp(qt)$ occur. Each sheaf is slope semistable, so its maximal slope is its slope. Boundedness now follows from \cite[Theorem~4.4]{La} and \cite{Add}. All constants below will depend only on $X$, $H$, $p$, $\rho$ and, where we say so, on $n$. They will not depend on the choice of $E$ in $\cS$. The slope $\mu=\mu_H(E)$ is the same for all $E\in\cS$, because it is determined by $p$.

There is an integer $n_0$ such that for every $n\ge n_0$ and every $E\in\cS$ the following two conditions hold.
\begin{enumerate}
\item[\textup{(C1)}] $E(n)$ is globally generated and $H^i(X,E(n))=0$ for all $i>0$.
\item[\textup{(C2)}] Every subsheaf $G\subset E(n)$ with $0<\rk G<\rk E$ satisfies
\[
\frac{h^0(X,G)}{\rk G}<\frac{h^0(X,E(n))}{\rk E}.
\]
\end{enumerate}
For (C1) use uniform Serre vanishing and generation. For (C2) choose $q>0$ with $qH$ very ample. For $n=q\ell+j$, $0\le j<q$, apply the Le Potier--Simpson estimate \cite[Theorem~5.1 and its proof]{AK} to $E(j)$ with polarization $qH$ and subsheaf $G(-q\ell)$. The reduced polynomial comparison is preserved under $t\mapsto qt+j$. The estimate gives the weak inequality in (C2). The discussion following (5.1) in the proof of \cite[Theorem~5.1]{AK} shows that equality in this estimate forces $G(-q\ell)$ and $E(j)$ to have the same reduced Hilbert polynomial. This contradicts the stability of $E(j)$. The multiplicities in the estimate are proportional to ranks on $X$. There are only finitely many polynomials $r p(qt+j)$ to consider.

For $E\in\cS$ and $n\ge n_0$ we write
\[
r=\rk E,\qquad V=H^0(X,E(n)),\qquad N=\dim V=r\,p(n)\le\rho\,p(n).
\]

\subsection{The gap lemma}
Condition (C2) is a strict inequality between rational numbers with bounded denominators. So there is a gap.

\begin{lemma}\label{lem:gap}
Let $E\in\cS$ and $n\ge n_0$. Every nonzero proper subsheaf $G\subsetneq E(n)$ satisfies
\[
\frac{h^0(X,G)}{N}\le\frac{\rk G}{r}-\frac{1}{rN}.
\]
\end{lemma}

\begin{proof}
We claim that $r\,h^0(X,G)<N\rk G$. If $\rk G<r$, this is (C2). Let $\rk G=r$. If $h^0(X,G)=N$, then $H^0(X,G)=V$. Since $V$ generates $E(n)$, this gives $G=E(n)$, which is not the case. So $h^0(X,G)<N$, and the claim holds. Both sides of the claim are integers, so $N\rk G-r\,h^0(X,G)\ge 1$. Now divide by $rN$.
\end{proof}

\subsection{Multiplication of sections}
The last step of the proof uses the full space of sections.
\begin{lemma}\label{lem:mult}
Fix $n\ge n_0$. For all sufficiently large $a$, uniformly in $E\in\cS$ and all closed points $x$ where $E$ is locally free, the map
\[
 H^0(X,\mm_x(aH))\otimes V\longrightarrow H^0(X,E(n+a)\otimes\mm_x)
\]
is surjective.
\end{lemma}
\begin{proof}
The kernels $K=M_{E(n)}$ form a bounded family. Indeed, on a finite type flat parameter family we may restrict to the open locus where (C1) holds at $n$. Cohomology and base change give a locally free direct image, and relative evaluation is surjective with flat kernel commuting with base change. Thus for $a\gg0$ uniformly, $K(a)$ is globally generated and $H^1(X,K(a))=0$. As $K$ is locally free at $x$, the sequence
\[
0\to K(a)\otimes\mm_x\to K(a)\to K(a)|_x\to0
\]
gives $H^1(X,K(a)\otimes\mm_x)=0$. Tensoring evaluation for $E(n)$ with $\mm_x(aH)$ preserves exactness because $E(n)$ is locally free at $x$ and $\mm_x$ is locally free elsewhere. Taking sections proves the assertion.
\end{proof}

\subsection{A lemma in linear algebra}
The next lemma is a form of the Flanders--Atkinson lemma on linear spaces of matrices of bounded rank; compare \cite{Fl,AtL}. We include a short proof over any infinite field.

\begin{lemma}\label{lem:linear}
Let $S,V,B$ be finite-dimensional vector spaces over an infinite field, and let $S\times V\to B$, $(s,\varphi)\mapsto s\varphi$, be a bilinear map. Choose $s_0\in S$ such that the linear map $V\to B$, $\varphi\mapsto s_0\varphi$, has the largest possible rank. Let $W\subset V$ be its kernel. Then
\[
s\varphi\in s_0V\qquad\text{for all } s\in S \text{ and all } \varphi\in W .
\]
\end{lemma}

\begin{proof}
Let $q$ be the rank of $s_0$. Choose $v_1,\dots,v_q\in V$ such that $s_0v_1,\dots,s_0v_q$ is a basis of $s_0V$. Let $s\in S$ and $\varphi\in W$. For a scalar $t\neq 0$ the map given by $s_0+ts$ has rank at most $q$, and it sends $\varphi$ to $t\,s\varphi$. So the $q+1$ vectors
\[
(s_0+ts)v_1,\ \dots,\ (s_0+ts)v_q,\ s\varphi
\]
are linearly dependent for every $t\ne 0$. Their wedge product is a polynomial in $t$. It vanishes for all $t\neq 0$, and the field is infinite, so it also vanishes for $t=0$. Hence $s_0v_1,\dots,s_0v_q,s\varphi$ are linearly dependent, and $s\varphi\in s_0V$.
\end{proof}

\section{From hypersurfaces to \texorpdfstring{$X$}{X}}\label{sec:reduction}

We now prove Theorem~\ref{thm:reduction}. We prove a uniform version, which we need later. We keep the set-up of Section~\ref{subsec:setup}.

\begin{theorem}\label{thm:uniform}
Fix $n\ge n_0$. There is an integer $a_1=a_1(X,H,p,\rho,n)$ with the following property. Let $E\in\cS$, let $a\ge a_1$, and let $m=n+a$. Assume that for a general point $x\in X$ there is a Zariski dense subset $D_x\subset|aH-x|$ such that every $Y\in D_x$ is smooth and $M_{E(m)|_Y}$ is $\mu_{H|_Y}$-semistable. Then $M_{E(m)}$ is $\mu_H$-stable.
\end{theorem}

\begin{proof}
\emph{Choice of $a_1$.} Put $R=\rk M_{E(n+a)}=r(p(n+a)-1)$ and $u=H^d/d!$. For $a$ large, $aH$ is very ample. At every closed point $x$ the space $S=H^0(X,\mm_x(aH))$ satisfies
\[
 \dim S=h^0(X,\OO_X(aH))-1=u a^d+O(a^{d-1}),\qquad
 R=r u a^d+O(a^{d-1}).
\]
Consequently there is a uniform constant $C>0$ such that for $1\le g\le r$,
\begin{equation}\label{eq:C}
 \frac{g\dim S-N}{R}\ge\frac gr-\frac Ca .
\end{equation}
Indeed $r\le\rho$ and $N=rp(n)$ take only finitely many values. Choose $a_1$ so that for every $a\ge a_1$ these estimates and Lemma~\ref{lem:mult} hold, $aH$ is very ample, $R>N$, $\mu+(n+a)H^d>0$, and
\begin{equation}\label{eq:a}
 a>C rN .
\end{equation}

\emph{Start of the proof.} Let $a\ge a_1$ and $M=M_{E(m)}$. Assume that $M$ is not $\mu_H$-stable. Then there is a subsheaf $F\subset M$ with $0<\rk F<R$ and $\mu_H(F)\ge\mu_H(M)$. We replace $F$ by its saturation. This does not change the rank and does not decrease the slope. So $M/F$ is torsion-free. Put $\theta=\rk F/R$.

The sheaves $E$ and $M/F$ are torsion-free, so they are locally free on a nonempty open subset of $X$. Hence we can choose a point $x$ that satisfies the assumption of the theorem and at which $E$ and $M/F$ are locally free. Then $M$ and $F$ are also locally free at $x$. We denote fibres at $x$ by $|_x$. We get
\[
M|_x=H^0(X,E(m)\otimes\mm_x),\qquad F|_x\subset M|_x,\qquad \dim F|_x=\rk F .
\]
Put $S=H^0(X,\OO_X(aH)\otimes\mm_x)$ and $B=M|_x/F|_x$. Multiplication of sections gives a bilinear map
\begin{equation}\label{eq:bil}
S\times V\longrightarrow M|_x\longrightarrow B .
\end{equation}
The elements $s\in S$ for which $V\to B$ has the largest possible rank form a nonempty Zariski open subset of $S$. Since $D_x$ is dense in $\PP(S)=|aH-x|$, we can choose $s_0\in S$ such that this rank is the largest possible and such that $Y=Z(s_0)$ lies in $D_x$. Put
\[
W=\{\varphi\in V:\ s_0\varphi\in F|_x\},\qquad k=\dim W .
\]

\medskip
\noindent\textbf{Step 1. We have $k\ge\theta N$.}
The divisor $Y$ is smooth, and it is connected because it is ample and $d\ge 2$ \cite[Corollary~III.7.9]{Ha}. 
So $Y$ is irreducible. The sheaves $E(m)$, $M$, $F$ and $M/F$ are torsion-free on the integral scheme $X$. So $s_0$ is a non-zero-divisor on each of them.
For each of these sheaves $A$, the resolution of $\OO_Y$ by $\OO_X(-Y)\to\OO_X$ therefore gives $\operatorname{Tor}_i^X(A,\OO_Y)=0$ for $i>0$. In particular, the evaluation sequence for $E(m)$ stays exact on $Y$, and $F|_Y\to M|_Y$ is injective. The local ring of $X$ at the generic point of $Y$ is a discrete valuation ring, so the torsion-free sheaf $A$ is locally free there and its rank is unchanged. To compute its first Chern class, restrict a finite locally free resolution of $A$ to $Y$. The Tor vanishing shows that it is still a resolution. Taking determinants gives $c_1(A|_Y)=c_1(A)|_Y$.

By (C1) we have $H^1(X,E(n))=0$. So the sequence $0\to E(n)\xrightarrow{s_0}E(m)\to E(m)|_Y\to 0$ gives
\[
0\longrightarrow V\xrightarrow{\ s_0\ }H^0(X,E(m))\longrightarrow H^0(Y,E(m)|_Y)\longrightarrow 0 .
\]
Let $M_Y=M_{E(m)|_Y}$. The snake lemma gives an exact sequence
\[
0\longrightarrow V\otimes\OO_Y\xrightarrow{\ s_0\ }M|_Y\longrightarrow M_Y\longrightarrow 0 .
\]
So $\rk M_Y=R-N>0$. Let $K=F|_Y\cap(V\otimes\OO_Y)$, and let $Q\subset M_Y$ be the image of $F|_Y$. We have an exact sequence $0\to K\to F|_Y\to Q\to 0$.

For a sheaf $A$ on $Y$ we write $\deg A=c_1(A)\cdot(H|_Y)^{d-2}$. Then
\[
\deg M_Y=\deg M|_Y=-a\,c_1(E(m))\cdot H^{d-1}<0 .
\]
Since $K$ is a subsheaf of a trivial bundle, $\deg K\le 0$. We use $\mu_H(F)\ge\mu_H(M)$ and the semistability of $M_Y$, and we get
\[
\theta\deg M_Y\ \le\ \deg F|_Y\ \le\ \deg Q\ \le\ \frac{\rk Q}{R-N}\,\deg M_Y .
\]
This also holds if $Q=0$. We divide by the negative number $\deg M_Y$ and get $\rk Q\le\theta(R-N)$. Hence
\[
\rk K=\rk F-\rk Q\ \ge\ \theta R-\theta(R-N)=\theta N .
\]
Finally, $K$ is the kernel of the map $\psi\colon V\otimes\OO_Y\to(M/F)|_Y$. Near $x$ this is a map of vector bundles, and at $x$ it is the map $V\to B$, $\varphi\mapsto s_0\varphi$, with kernel $W$. The rank of a map of vector bundles at a special point is at most its rank at the generic point. So $k=\dim W\ge\rk K\ge\theta N$.

\medskip
\noindent\textbf{Step 2. Let $G=\im(W\otimes\OO_X\to E(n))$. Then $\theta\ge\dfrac{\rk G}{r}-\dfrac{C}{a}$.}
Note that $k\ge\theta N>0$, so $W\neq 0$ and $G\ne 0$. By Lemma~\ref{lem:linear}, applied to \eqref{eq:bil}, we have
\begin{equation}\label{eq:SW}
s\varphi\in F|_x+s_0V\qquad\text{for all } s\in S,\ \varphi\in W .
\end{equation}
Let $P_x\subset M|_x$ be the span of these products. Its image in $B$ has dimension at most $N-k$, so $\dim P_x\le \rk F+N-k$. Put $g=\rk G$ and choose $w_1,\ldots,w_g\in W$ linearly independent at the generic point over $\CC(X)$. The map
\[
 S^{\oplus g}\to P_x,\qquad (s_i)\mapsto\sum_i s_i w_i
\]
is injective. Indeed, after trivialising $\OO_X(aH)$ at the generic point, a relation forces every $s_i$ to vanish there and hence on $X$. Thus $\rk F\ge g\dim S-(N-k)$. Dividing by $R$ and applying \eqref{eq:C} proves the estimate.

\medskip
\noindent\textbf{Step 3. End of the proof.}
\emph{Case 1: $G=E(n)$.} Then $\rk G=r$. Steps 1 and 2 and \eqref{eq:a} give
\[
k\ \ge\ \theta N\ \ge\ N-\frac{CN}{a}\ >\ N-1 .
\]
So $k=N$. This means that $s_0$ gives the zero map $V\to B$. Since $s_0$ has the largest possible rank, every $s\in S$ gives the zero map. So $s\varphi\in F|_x$ for all $s\in S$ and $\varphi\in V$. By Lemma~\ref{lem:mult} these products span $M|_x$. So $F|_x=M|_x$ and $\rk F=R$. This is a contradiction.

\emph{Case 2: $G\ne E(n)$.} Since $W\subset H^0(X,G)$, we have $k\le h^0(X,G)$. Step 1 and Lemma~\ref{lem:gap} give
\[
\theta\ \le\ \frac{k}{N}\ \le\ \frac{h^0(X,G)}{N}\ \le\ \frac{\rk G}{r}-\frac{1}{rN} .
\]
Together with Step 2 we get $\frac{1}{rN}\le\frac{C}{a}$, that is, $a\le C\,rN$. This contradicts \eqref{eq:a}.
\end{proof}

\begin{proof}[Proof of Theorem~\ref{thm:reduction}]
Repeat the proof of Theorem~\ref{thm:uniform} for the family consisting of $E$ alone. The given $n$ satisfies (C1) and (C2) for this sheaf. All further vanishing and generation conditions on $E(n+a)$ and $M_{E(n)}(a)$ hold for sufficiently large $a$.
\end{proof}

\begin{remark}
In Step 1 we use only one divisor $Y$ for each $a$. This is why a dense set $D_x$ is enough, and why the set of good points $x$ may depend on $a$. Lemma~\ref{lem:linear} then controls all other sections $s\in S$ at once.
\end{remark}

\section{Surfaces}\label{sec:surfaces}

In this section $(X,H)$ is a smooth projective surface with $H$ ample, except in Proposition~\ref{prop:converse}, Corollary~\ref{cor:slope} and Section~\ref{subsec:examples}, where $X$ can have any dimension $d\ge 2$.

\subsection{Stable sheaves}

We first prove the part of Butler's theorem \cite[Theorem~1.2]{Bu} used below.
\begin{lemma}\label{lem:curve}
Let $C$ be a smooth projective curve of genus $g\ge2$ and $T$ a semistable bundle of slope $u\ge2g$. Then $T$ is globally generated and $M_T$ is semistable.
\end{lemma}
\begin{proof}
Serre duality and semistability give $H^1(T)=H^1(T(-z))=0$ for every point $z$. Thus $T$ is generated, and Riemann--Roch gives
$\mu(M_T^\vee)=u/(u-g)\le2$.

First, $D=M_{\omega_C}^\vee$ is semistable of slope $2$. Indeed, any nonzero quotient bundle $B$ of rank $b$ is generated and $H^0(B^\vee)=0$, since $H^0(M_{\omega_C})=0$. A general $(b+1)$-tuple of sections generates $B$ everywhere. At each point the failure of generation has codimension two in the space of tuples by the determinantal rank formula, and the point varies in a curve. Dualising this presentation yields
\[
 0\to B^\vee\to\OO_C^{b+1}\to\det B\to0.
\]
Hence $h^0(\det B)\ge b+1$. Clifford's theorem gives $\deg B\ge2b$ if $\det B$ is special. Otherwise Riemann--Roch gives $\deg B\ge b+g\ge2b$ since $b\le g-1$.

Suppose $M_T^\vee$ has a semistable quotient bundle $A$ of rank $s$ and degree $e$ with $e/s<u/(u-g)$, as would occur for its last Harder--Narasimhan quotient in the unstable case. Then $0<e/s<2$. Indeed $A$ is generated with $H^0(A^\vee)=0$, so the preceding determinant argument gives positive degree. Since $\Hom(D,A)=0$, the canonical evaluation sequence tensored by $A$ gives an injection
\[
 H^0(\omega_C)\otimes H^0(A)\hookrightarrow H^0(\omega_C\otimes A).
\]
Consequently $g h^0(A)\le e+s(g-1)$ by duality and Riemann--Roch.

Let $W^\vee$ be the image of $H^0(T)^\vee\to H^0(A)$ from dual evaluation, and write $w=\dim W$. Then $W\subset H^0(T)$ and $A^\vee\subset W\otimes\OO_C$ lies in the kernel of evaluation to $T$. Thus the nonzero image $J$ of $W\otimes\OO_C\to T$ has rank at most $w-s$ and $w\le h^0(J)$.

Every Harder--Narasimhan factor $B$ of $J$ has slope $v\le u$. If $v>2g-2$, then $h^0(B)/\rk B=v+1-g$. Otherwise twist by an effective divisor of the least degree $l$ for which $v+l>2g-2$. The twisted bundle has vanishing $H^1$ and $v+l\le2g-1$, so $h^0(B)/\rk B\le g$. In either case the bound is at most $u+1-g$. Summing gives
\[
 w\le(w-s)(u+1-g),\qquad
 \frac{s}{u-g}\le w-s\le h^0(A)-s\le\frac{e-s}{g}.
\]
This implies $e/s\ge u/(u-g)$, a contradiction.
\end{proof}

\begin{proposition}\label{prop:stable}
Fix $p$ and $\rho$ as in Section~\ref{subsec:setup}, with $d=2$. There is an integer $m_0=m_0(X,H,p,\rho)$ such that for every $E\in\cS$ and every $m\ge m_0$ the sheaf $E(m)$ is globally generated, $H^i(X,E(m))=0$ for $i>0$, and $M_{E(m)}$ is $\mu_H$-stable.
\end{proposition}

\begin{proof}
Choose $k\ge 1$ such that $L=kH$ is very ample. Choose $n_1\ge n_0$ such that
\begin{equation}\label{eq:n1}
nH^2+\mu-K_X\cdot H>0\qquad\text{for all } n\ge n_1 .
\end{equation}
We will use the $k$ values $n\in\{n_1,n_1+1,\dots,n_1+k-1\}$, and we will take $a=bk$ with $b\gg 0$. Every large integer $m$ has the form $m=n+a$ with such $n$ and $a$. So it is enough to check the assumption of Theorem~\ref{thm:uniform} for these $n$ and for all large $b$, where the bound on $b$ depends only on $X,H,p,\rho$.

\emph{Restriction to curves.} Every $E\in\cS$ is $\mu_L$-semistable. For $r\ge2$ take a slope Jordan--H\"older filtration with torsion-free stable factors $T_i$. By Langer's restriction theorem \cite[Corollary~5.4]{La} (see also \cite{Add}), for $b$ sufficiently large the restriction $E|_C$ is semistable on any smooth integral $C\in|bL|$ for which all $T_i|_C$ are torsion-free. The bound involves only the fixed polarized surface, $r$ and the discriminant $\Delta(E)=2r c_2(E)-(r-1)c_1(E)^2$. The latter takes finitely many values by boundedness. Indeed, stratify a finite type flat parameter family into finitely many smooth connected reduced strata and restrict a locally free resolution to the fibres. The Chern numbers are constant on each stratum. Thus one bound $b_0$ suffices. Each $T_i$ is locally free off a finite set, which a general curve avoids. In rank one simply avoid the singular locus of $E$.

Let $a_1$ be the maximum of the integers $a_1(X,H,p,\rho,n)$ of Theorem~\ref{thm:uniform} for the $k$ chosen values of $n$. Let $b\ge b_0$ and $a=bk$, and assume that $a\ge a_1$. A general curve in $|aH|$ is smooth and irreducible by Bertini's theorem, and it avoids the finite set where $E$ or one of the chosen factors fails to be locally free. So there is a nonempty open subset $U_a\subset|aH|$ such that every $C\in U_a$ is a smooth irreducible curve and $E|_C$ is a semistable bundle.

\emph{Curves through a general point.} Since $aH$ is very ample, the sets $|aH-x|$, $x\in X$, are pairwise different hyperplanes in $|aH|$. The complement of $U_a$ is a proper closed subset, and it contains only finitely many hyperplanes. So for all but finitely many $x\in X$ the set $D_x=U_a\cap|aH-x|$ is nonempty and open in $|aH-x|$, hence dense.

\emph{Butler's theorem.} Let $C\in D_x$ and $m=n+a$. By adjunction, $2g(C)-2=a^2H^2+a\,K_X\cdot H$. So $g(C)\ge 2$ for large $a$. We compute
\[
\mu(E(m)|_C)-2g(C)=a\bigl((n+a)H^2+\mu\bigr)-a^2H^2-a\,K_X\cdot H-2
=a\bigl(nH^2+\mu-K_X\cdot H\bigr)-2 .
\]
The number $nH^2+\mu-K_X\cdot H$ is positive by \eqref{eq:n1} and lies in $\frac1r\ZZ$, so it is at least $1/\rho$. Hence the difference is positive for large $a$. The bound on $a$ depends only on $X,H,\mu,n_1$. Since twisting preserves semistability on $C$, Lemma~\ref{lem:curve} shows that $M_{E(m)|_C}$ is semistable.

So the assumption of Theorem~\ref{thm:uniform} holds for each of the $k$ values of $n$ and for all large $b$. That theorem shows that $M_{E(m)}$ is $\mu_H$-stable. The other two statements follow from (C1), since $m\ge n_0$.
\end{proof}

\subsection{Semistable sheaves}

\begin{proposition}\label{prop:semistable}
Let $m_0=m_0(X,H,p,\rho)$ be as in Proposition~\textup{\ref{prop:stable}}, and let $m\ge m_0$. Let $E$ be a Gieseker $H$-semistable torsion-free sheaf with $p_H(E,t)=p(t)$ and $\rk E\le\rho$. Then $E(m)$ is globally generated without higher cohomology, and $M_{E(m)}$ is both Gieseker $H$-semistable and $\mu_H$-semistable. If $E$ is Gieseker $H$-polystable, then $M_{E(m)}$ is both Gieseker $H$-polystable and $\mu_H$-polystable. If $E$ is not Gieseker $H$-stable, then $M_{E(m)}$ is not Gieseker $H$-stable, and so not $\mu_H$-stable.
\end{proposition}

\begin{proof}
Let $0=E_0\subset E_1\subset\dots\subset E_\ell=E$ be a Jordan--H\"older filtration \cite[Proposition~1.5.2]{HL}. Its factors $B_i=E_i/E_{i-1}$ are Gieseker stable and torsion-free, and $p_H(B_i,t)=p(t)$. So $B_i\in\cS$, and Proposition~\ref{prop:stable} applies to each $B_i$ with the same $m_0$. By induction on $i$, each $E_i(m)$ is globally generated without higher cohomology. Since $H^1(X,E_{i-1}(m))=0$, the snake lemma gives exact sequences
\[
0\longrightarrow M_{E_{i-1}(m)}\longrightarrow M_{E_i(m)}\longrightarrow M_{B_i(m)}\longrightarrow 0 .
\]
From \eqref{eq:def} for $B_i(m)$ we compute
\[
\rk M_{B_i(m)}=\rk B_i\cdot(p(m)-1),\qquad
p_H(M_{B_i(m)},t)=\frac{p(m)\,\chi(\OO_X(tH))-p(m+t)}{p(m)-1}.
\]
The second formula does not depend on $i$. So $M_{E(m)}$ has a filtration whose factors are $\mu_H$-stable, hence Gieseker stable, and all have the same reduced Hilbert polynomial. Therefore $M_{E(m)}$ is Gieseker semistable, and so it is $\mu_H$-semistable. If $E=\bigoplus B_i$, then $M_{E(m)}=\bigoplus M_{B_i(m)}$, and this proves the statement on polystable sheaves. If $E$ is not stable, then $\ell\ge 2$, and $M_{E_1(m)}$ is a proper nonzero subsheaf of $M_{E(m)}$ with the same reduced Hilbert polynomial.
\end{proof}

\subsection{The converse}
The converse follows by comparing two slopes. The semistability implication for vector bundles appears in \cite[Remark~6.4]{Mo}. We give the argument for torsion-free sheaves in every dimension $d\ge2$ and include the case of equality.

\begin{proposition}\label{prop:converse}
Let $(X,H)$ be a smooth projective variety of dimension $d\ge 2$ with $H$ ample, and let $E$ be a nonzero torsion-free sheaf on $X$.
\begin{enumerate}
\item[\textup{(1)}] If $E$ is not Gieseker $H$-stable, then for every $m\gg 0$ the sheaf $M_{E(m)}$ is not $\mu_H$-stable.
\item[\textup{(2)}] If $E$ is not Gieseker $H$-semistable, then for every $m\gg 0$ the sheaf $M_{E(m)}$ is not $\mu_H$-semistable.
\end{enumerate}
\end{proposition}

\begin{proof}
Assume that $E$ is not Gieseker stable. Then there is a subsheaf $E'\subset E$ with $0<\rk E'<\rk E$ and $p_H(E')\ge p_H(E)$. If $E$ is not Gieseker semistable, we can choose $E'$ with $p_H(E')>p_H(E)$. Let $m$ be so large that $E(m)$ and $E'(m)$ are globally generated without higher cohomology. Since $H^0(X,E'(m))\subset H^0(X,E(m))$, we have $M_{E'(m)}\subset M_{E(m)}$. The ranks are $\rk E'\cdot(p_H(E',m)-1)$ and $\rk E\cdot(p_H(E,m)-1)$. Both polynomials $p_H(E',m)$ and $p_H(E,m)$ have the leading term $\frac{H^d}{d!}m^d$. So $0<\rk M_{E'(m)}<\rk M_{E(m)}$ for $m\gg 0$. The slopes are
\begin{equation}\label{eq:slopes}
\mu_H(M_{E'(m)})=-\frac{\mu_H(E')+mH^d}{p_H(E',m)-1},\qquad
\mu_H(M_{E(m)})=-\frac{\mu_H(E)+mH^d}{p_H(E,m)-1}.
\end{equation}
The inequality $p_H(E')\ge p_H(E)$ implies $\mu_H(E')\ge\mu_H(E)$. There are two cases.

\emph{Case 1: $\mu_H(E')=\mu_H(E)$.} 
Then the two numerators $\mu_H(E')+mH^d$ and $\mu_H(E)+mH^d$ in \eqref{eq:slopes} are equal, and they are positive for $m\gg0$. For $m\gg 0$ we have $p_H(E',m)\ge p_H(E,m)$. So $\mu_H(M_{E'(m)})\ge\mu_H(M_{E(m)})$. This inequality is strict if $p_H(E')>p_H(E)$.

\emph{Case 2: $\mu_H(E')>\mu_H(E)$.} Put $h=H^d$ and $\kappa=\frac12K_X\cdot H^{d-1}$. By Riemann--Roch,
\[
p_H(E,m)=\frac{h}{d!}\,m^d+\frac{\mu_H(E)-\kappa}{(d-1)!}\,m^{d-1}+O(m^{d-2}).
\]
So
\[
\mu_H(M_{E(m)})=-\frac{d!}{m^{d-1}}\left(1-\frac{(d-1)\mu_H(E)-d\kappa}{h\,m}+O(m^{-2})\right),
\]
and the same formula holds for $E'$. We subtract and get
\[
\mu_H(M_{E'(m)})-\mu_H(M_{E(m)})=\frac{(d-1)\,d!\,\bigl(\mu_H(E')-\mu_H(E)\bigr)}{h}\,m^{-d}+O(m^{-d-1}).
\]
This is positive for $m\gg 0$.

In both cases $M_{E(m)}$ is not $\mu_H$-stable. If $E$ is not Gieseker semistable, the inequality is strict in both cases, so $M_{E(m)}$ is not $\mu_H$-semistable.
\end{proof}

\begin{proof}[Proof of Theorem~\ref{thm:main}]
The Hilbert polynomial of $E$ determines $p=p_H(E,\cdot)$. Take $\rho=\rk E$. The ``only if'' parts, and the statement on $m_0$, are Propositions~\ref{prop:stable} and~\ref{prop:semistable}. The ``if'' parts are Proposition~\ref{prop:converse}.
\end{proof}

\begin{corollary}\label{cor:slope}
Let $(X,H)$ be a smooth projective variety of dimension $d\ge 2$ with $H$ ample, and let $E$ be a torsion-free sheaf that is $\mu_H$-semistable but not Gieseker $H$-semistable. Then for every $m\gg 0$ the sheaf $M_{E(m)}$ is not $\mu_H$-semistable.
\end{corollary}

\begin{proof}
This is a special case of Proposition~\ref{prop:converse}(2).
\end{proof}

\subsection{Explicit examples}\label{subsec:examples}
Corollary~\ref{cor:slope} gives many examples in which $M_{E(m)}$ is unstable for large $m$. In the examples of Proposition~\ref{prop:examples} this happens for every $m\ge 0$.

\begin{proof}[Proof of Proposition~\ref{prop:examples}]
Let $F_i$ be the class of the pullback of a point from the $i$-th factor of $X=(\PP^1)^d$. Then $H=F_1+\dots+F_d$ and $F_i^2=0$. So
\[
H^{d-1}=(d-1)!\sum_{j=1}^{d}\prod_{i\neq j}F_i,\qquad
c_1(\OO(a_1,\dots,a_d))\cdot H^{d-1}=(d-1)!\sum_{i=1}^{d}a_i .
\]

(1) Let $E_1=\OO(2,0,0,\dots,0)\oplus\OO(1,1,0,\dots,0)$. Both summands are globally generated line bundles of degree $2(d-1)!$. So $E_1$ is globally generated and $\mu_H$-polystable. For $m\ge 0$ we have
\[
M_{E_1(m)}=M_{\OO(m+2,m,m,\dots,m)}\oplus M_{\OO(m+1,m+1,m,\dots,m)} .
\]
Both summands have the same degree $-(dm+2)(d-1)!<0$. Their ranks are
\[
(m+3)(m+1)^{d-1}-1\qquad\text{and}\qquad(m+2)^2(m+1)^{d-2}-1 .
\]
The second rank minus the first is
\[
(m+1)^{d-2}\bigl((m+2)^2-(m+3)(m+1)\bigr)=(m+1)^{d-2}>0 .
\]
So the second summand has the larger slope, and $M_{E_1(m)}$ is not $\mu_H$-semistable.

(2) Let $A=\OO(1,2,0,\dots,0)$ and $B=\OO(3,0,0,\dots,0)$. By the K\"unneth formula,
\[
\Ext^1(B,A)=H^1\bigl(X,\OO(-2,2,0,\dots,0)\bigr)=H^1(\PP^1,\OO(-2))\otimes H^0(\PP^1,\OO(2))\cong\CC^3 .
\]
Let $E_2$ be given by a non-split extension
\begin{equation}\label{eq:E2}
0\longrightarrow A\longrightarrow E_2\longrightarrow B\longrightarrow 0 .
\end{equation}
Both $A$ and $B$ are globally generated of degree $3(d-1)!$, and $H^1(X,A)=0$. So $E_2$ is globally generated and $\mu_H$-semistable.

\emph{$E_2$ is simple.} We have $\Hom(A,B)=\Hom(B,A)=0$. Let $f$ be an endomorphism of $E_2$. The composition $A\to E_2\xrightarrow{f}E_2\to B$ is zero, so $f$ maps $A$ to $A$. Hence $f$ acts on $A$ and on $B$ by scalars $\alpha$ and $\beta$. The map $f-\alpha$ is zero on $A$, so it factors through a map $B\to E_2$. The composition of this map with $E_2\to B$ is $\beta-\alpha$. If $\beta\ne\alpha$, then \eqref{eq:E2} splits, which is not the case. So $\beta=\alpha$, and $f-\alpha$ comes from a map $B\to A$, which is zero. Hence $f=\alpha$.

\emph{The family.} We have $\Hom(A,E_2)=\CC$, because $\Hom(A,B)=0$. So an isomorphism between two such bundles maps $A$ to $A$ and induces an isomorphism on $B$. It follows that two bundles are isomorphic if and only if their extension classes are proportional. So the isomorphism classes are parametrised by $\PP(\Ext^1(B,A))\cong\PP^2$. On $X\times\PP(\Ext^1(B,A))$ the identity in $\Ext^1(B,A)\otimes\Ext^1(B,A)^\vee$ gives the universal extension of the pullback of $B$ by the pullback of $A$ tensored with $\OO_{\PP^2}(1)$.

\emph{Instability.} Let $m\ge 0$. Since $H^1(X,A(m))=0$, we have an exact sequence
\[
0\longrightarrow M_{A(m)}\longrightarrow M_{E_2(m)}\longrightarrow M_{B(m)}\longrightarrow 0 .
\]
Both $M_{A(m)}$ and $M_{B(m)}$ have degree $-(dm+3)(d-1)!<0$. The rank of $M_{A(m)}$ minus the rank of $M_{B(m)}$ is
\[
(m+1)^{d-2}\bigl((m+2)(m+3)-(m+4)(m+1)\bigr)=2(m+1)^{d-2}>0 .
\]
So $\mu_H(M_{A(m)})>\mu_H(M_{E_2(m)})$, and $M_{E_2(m)}$ is not $\mu_H$-semistable.
\end{proof}

\begin{remark}\label{rem:notmu}
Slope stability of $E$ is not necessary in Theorem~\ref{thm:main}(1). Let $(X,H)$ be a smooth projective surface with $H$ ample, and let $Z=\{z_1,z_2,z_3\}$ consist of three distinct closed points of $X$. The sequence $0\to I_Z\to\OO_X\to\OO_Z\to0$ embeds $H^0(\OO_Z)/\CC=\CC^3/\CC(1,1,1)$ into $H^1(X,I_Z)=\Ext^1(\OO_X,I_Z)$. Let
\[
0\longrightarrow I_Z\longrightarrow E\longrightarrow\OO_X\longrightarrow0
\]
be the extension given by the class of $(c_1,c_2,c_3)$, where the $c_i\in\CC$ are pairwise distinct. Then $p_H(E,t)=\chi(\OO_X(tH))-\frac32$ and $\mu_H(I_Z)=\mu_H(E)=0$. So $E$ is not $\mu_H$-stable.

But $E$ is Gieseker stable. Let $L\subset E$ be a subsheaf of rank one. If $L\subset I_Z$, then $p_H(L)\le p_H(I_Z)<p_H(E)$. Otherwise $L$ embeds into $\OO_X$, so $L\cong I_W(-D)$ with $D\ge0$ a divisor and $W$ a finite subscheme. If $D\neq0$, then $\mu_H(L)<0$. If $D=0$, then the extension splits over $I_W\subset\OO_X$. It does not split over $\OO_X$, because the $c_i$ are not all equal. For a reduced point $w$, the kernel of $\Ext^1(\OO_X,I_Z)\to\Ext^1(I_w,I_Z)$ is the image of $\Ext^1(\CC(w),I_Z)\cong\Hom(\CC(w),\OO_Z)$. This image is zero if $w\notin Z$, and it is spanned by the class of the $i$-th unit vector if $w=z_i$. Since the $c_i$ are pairwise distinct, the class of $E$ is not in it. So $W$ has length at least $2$, and $p_H(L)\le\chi(\OO_X(tH))-2<p_H(E)$. By Theorem~\ref{thm:main}, $M_{E(m)}$ is $\mu_H$-stable for $m\gg0$.
\end{remark}

\section{Moduli spaces}\label{sec:moduli}

Let $(X,H)$ be a smooth projective surface with $H$ ample. In this section we prove Theorem~\ref{thm:moduli}. We use \cite[Theorem~6.4 and Section~6]{AK} with a very ample multiple $qH$. Replacing $P(t)$ by $P(qt)$ leaves the moduli problem unchanged, as polynomial comparison and the polynomial itself are recovered by rescaling the variable. The slope stable locus is open in every characteristic. Indeed, in a bounded family the torsion-free quotients $F\to Q$ with $0<\rk Q<\rk F$ and $\mu_H(Q)\le\mu_H(F)$ have only finitely many Hilbert polynomials, by Grothendieck's lemma \cite[Lemma~1.7.9]{HL}. So the complement is a finite union of images of relative Quot schemes, which are projective over the base. Hence it is closed. It is invariant under change of bases, so the statement descends to the geometric quotient $M_H^s$.

\begin{lemma}\label{lem:recover}
Let $Q$ be a globally generated torsion-free sheaf on $X$ with $H^i(X,Q\otimes\omega_X)=0$ for $i=1,2$. Then the natural map $H^0(X,Q)^\vee\to\Hom(M_Q,\OO_X)$ is an isomorphism, and $Q$ is isomorphic to the cokernel of the canonical map
\[
M_Q\longrightarrow\Hom(M_Q,\OO_X)^\vee\otimes\OO_X .
\]
In particular, if $Q'$ satisfies the same assumptions and $M_Q\cong M_{Q'}$, then $Q\cong Q'$.
\end{lemma}

\begin{proof}
By Serre duality, $\Ext^i(Q,\OO_X)\cong H^{2-i}(X,Q\otimes\omega_X)^\vee=0$ for $i=0,1$. We apply $\Hom(-,\OO_X)$ to \eqref{eq:def} for $Q$ and get the isomorphism. Under this isomorphism the canonical map becomes the inclusion $M_Q\to H^0(X,Q)\otimes\OO_X$. Its cokernel is $Q$.
\end{proof}

\begin{lemma}\label{lem:tangent}
Let $Q$ be as in Lemma~\textup{\ref{lem:recover}}, and assume also that $H^1(X,Q)=0$. Then the map $\Ext^1(Q,Q)\to\Ext^1(M_Q,M_Q)$, which sends a first-order deformation of $Q$ to the induced deformation of $M_Q$, is injective.
\end{lemma}

\begin{proof}
Write $M=M_Q$ and $\mathcal{H}=H^0(X,Q)\otimes\OO_X$. We apply $\Hom(-,Q)$ and $\Hom(M,-)$ to $0\to M\to\mathcal{H}\to Q\to 0$ and get two exact sequences
\begin{align*}
\Hom(\mathcal{H},Q)&\xrightarrow{\ \alpha\ }\Hom(M,Q)\xrightarrow{\ \delta\ }\Ext^1(Q,Q)\longrightarrow\Ext^1(\mathcal{H},Q)=0,\\
\Hom(M,\mathcal{H})&\xrightarrow{\ \beta\ }\Hom(M,Q)\xrightarrow{\ \delta'\ }\Ext^1(M,M).
\end{align*}
The last term of the first sequence vanishes because $H^1(X,Q)=0$. Thus every first-order deformation of $Q$ has the form $\delta(f)$ for some $f\colon M\to Q$. To see what happens to its kernel, write $\pi\colon\mathcal H\to Q$ for evaluation. Inside $\mathcal H\otimes_{\CC}\CC[\epsilon]/(\epsilon^2)$ consider the subsheaf of local sections
\[
 u+\epsilon v,\qquad u\in M,\quad \pi(v)=f(u).
\]
Projection onto $u$ gives the pullback of the evaluation sequence along $f$. This is the extension $\delta'(f)$ of $M$ by $M$. The quotient by this subsheaf gives the pushout along $-f$, hence the extension $-\delta(f)$ of $Q$ by $Q$. In both extensions multiplication by $\epsilon$ identifies the quotient term with the subobject, so both families are flat over the dual numbers. By base change and Nakayama's lemma the quotient map induces an isomorphism on global sections, since it does so on the special fibre. Its kernel is therefore the evaluation kernel.

We check that $\im\alpha=\im\beta$. Any map $h\colon\mathcal H\to Q$ lifts to an endomorphism of $\mathcal H$ by applying $H^0(h)$ to the coefficient space $H^0(X,Q)$. Restricting this lift to $M$ gives $\im\alpha\subseteq\im\beta$.

By Lemma~\ref{lem:recover}, every map $M\to\OO_X$ extends to $\mathcal{H}\to\OO_X$. So every map $g\colon M\to\mathcal{H}$ extends to a map $\tilde g\colon\mathcal{H}\to\mathcal{H}$. Then $\beta(g)$ is the restriction to $M$ of the composition $\mathcal{H}\xrightarrow{\tilde g}\mathcal{H}\to Q$. So $\beta(g)\in\im\alpha$. Thus the two images agree. By exactness, $\delta(f)$ vanishes if and only if $\delta'(f)$ vanishes. This proves injectivity.
\end{proof}

\begin{proof}[Proof of Theorem~\ref{thm:moduli}]
Let $r$ be the rank determined by $P$, put $p=P/r$ and take $\rho=r$. Let $\cS$ and $m_0$ be as in Proposition~\ref{prop:stable}. Since $\cS$ is bounded, we can choose $m_1\ge m_0$ such that $H^i(X,B(m)\otimes\omega_X)=0$ for all $i>0$, all $B\in\cS$ and all $m\ge m_1$. Let $m\ge m_1$.

\emph{The morphism.} Let $E$ be Gieseker semistable with Hilbert polynomial $P$. By Proposition~\ref{prop:semistable}, $E(m)$ is globally generated without higher cohomology, and $M_{E(m)}$ is Gieseker semistable. By additivity in \eqref{eq:def} its Hilbert polynomial is $P_m$.

Now let $\mathcal{E}$ be a flat family of such sheaves over a locally Noetherian scheme $T$. Write $p_T\colon X\times T\to T$ for the projection. Then $(p_T)_*(\mathcal{E}(m))$ is locally free and commutes with base change, and the evaluation map
\[
p_T^*(p_T)_*(\mathcal{E}(m))\longrightarrow\mathcal{E}(m)
\]
is surjective. Its kernel is flat over $T$, and its fibres are the bundles $M_{\mathcal{E}_t(m)}$. If we replace $\mathcal{E}$ by $\mathcal{E}\otimes p_T^*\mathcal{L}$ for a line bundle $\mathcal{L}$ on $T$, the kernel is also tensored with $p_T^*\mathcal{L}$. So we get a morphism of moduli functors. The moduli spaces corepresent these functors \cite[Theorem~6.4]{AK}. This gives the morphism $\overline{\Phi}_m$.

\emph{Injectivity.} Closed points of $M_H(P)$ are $S$-equivalence classes. Each class contains exactly one polystable sheaf $\bigoplus_iB_i$ with $B_i\in\cS$. By Proposition~\ref{prop:semistable}, $\overline{\Phi}_m$ sends it to the class of the polystable bundle $\bigoplus_iM_{B_i(m)}$. Suppose that $\bigoplus_iB_i$ and $\bigoplus_jB'_j$ have the same image. Then $\bigoplus_iM_{B_i(m)}\cong\bigoplus_jM_{B'_j(m)}$. All summands are stable. So the two lists of summands agree up to order and isomorphism. By Lemma~\ref{lem:recover}, applied to the sheaves $B_i(m)$ and $B'_j(m)$, the lists $(B_i)$ and $(B'_j)$ also agree up to order and isomorphism.

\emph{Finiteness.} The schemes $M_H(P)$ and $M_H(P_m)$ are projective. So $\overline{\Phi}_m$ is projective. Every closed fibre is zero-dimensional or empty by injectivity on closed points. By upper semicontinuity of fibre dimension for proper maps, a positive-dimensional fibre would give one over a closed point. Thus the morphism is quasi-finite and proper, hence finite.

\emph{The stable locus.} If $E$ is stable, then $M_{E(m)}$ is $\mu_H$-stable. If $E$ is semistable but not stable, then $M_{E(m)}$ is semistable but not stable by Proposition~\ref{prop:semistable}, so its class contains no stable sheaf. Hence the inverse image of $M_H^{\mu\text{-}s}(P_m)$ is $M_H^s(P)$. It follows that $\Phi_m$ is finite and injective on closed points.

\emph{Closed immersion.} At a stable sheaf $E$ the tangent space is $\Ext^1(E,E)$ \cite[Corollary~4.5.2]{HL}. To see why this applies in arbitrary characteristic, use the stable parameter scheme in \cite[Section~6]{AK}. In every characteristic, the change-of-bases group modulo common scalars acts freely on the stable locus of the ambient representation space, and the quotient there is a principal bundle. See the proof of \cite[Proposition~6.7]{AK}. The stable parameter scheme is an invariant locally closed subscheme, so by descent its quotient is a principal bundle too.

Over the dual numbers a point of the torsor over the residue field lifts by smoothness. Two lifts differ by change of bases, and the sheaf is recovered from the framed module by the relative construction in \cite[Section~6]{AK}. Thus tangent vectors classify first-order deformations up to isomorphism, with scalar automorphisms acting trivially. The same applies to the stable kernel. The differential of $\Phi_m$ at $[E]$ is the map of Lemma~\ref{lem:tangent} for $Q=E(m)$, since $\Ext^1(E,E)=\Ext^1(E(m),E(m))$. So it is injective.

Let $y$ be a closed point of the image. The finite fibre has a single point. Write $B$ for its local ring and $\mathfrak m$ for the maximal ideal. The tangent space of the fibre is the kernel of the differential, so $\mathfrak m/\mathfrak m^2=0$. Nakayama's lemma gives $\mathfrak m=0$, hence $B=\CC$. Thus the map $\OO\to(\Phi_m)_*\OO$ is surjective after tensoring with the residue field at $y$. Its cokernel is coherent because $\Phi_m$ is finite. A second application of Nakayama's lemma shows that the cokernel vanishes at $y$. It also vanishes outside the image. Hence it is zero, and $\Phi_m$ is a closed immersion.
\end{proof}

\section{Remarks}\label{sec:remarks}

\begin{remark}[Higher dimension]\label{rem:higher}
Over the complex numbers, here is a case in dimension $d\ge 4$ where the assumption of Theorem~\ref{thm:reduction} is known to hold. Let $X\subset\PP^{\ell}$ be a smooth complete intersection of dimension $d\ge 4$, let $H=\OO_X(1)$, and let $E=\OO_X$. For large $a$, Serre vanishing for the ideal sheaf of $X$ shows that every section of $\OO_X(a)$ comes from a form on $\PP^\ell$. A general member $Y$ through $x$ is smooth by Bertini away from $x$ and by separation of tangent directions at $x$. Thus $Y$ is a smooth complete intersection of dimension at least three. By the Lefschetz theorem, $\Pic(Y)=\ZZ\cdot\OO_Y(1)$. Every ample line bundle on $Y$ has at least two independent sections. So $M_{\OO_Y(m)}$ is stable for $m\ge 1$ by \cite{Sa}. In this case the conclusion of Theorem~\ref{thm:reduction} was known before, see \cite{ELM,JR,Sa}.

For sheaves of rank at least $2$ on a variety of dimension at least $3$, we do not know if the assumption on hypersurfaces always holds. The difficulty is that $Y$ and $E|_Y$ change with $a$, and so do the bounds that one gets on $Y$. By Proposition~\ref{prop:converse}, Gieseker stability of $E$ is necessary in every dimension. This leads to the following question.
\end{remark}

\begin{quote}
\textbf{Question.} \emph{Let $E$ be a Gieseker $H$-stable torsion-free sheaf of rank at least $2$ on a smooth projective variety of dimension at least $3$. Is $M_{E(m)}$ $\mu_H$-stable for all $m\gg 0$?}
\end{quote}

The analogous question for rank one has an affirmative answer. Choose $q>0$ such that $qH$ is very ample. Apply \cite[Corollary~4.4]{Re1} to each $E(j)$ with $0\le j<q$ and polarization $qH$. Writing $m=q\ell+j$ covers every sufficiently large $m$, and scaling $H$ preserves slope stability.

In characteristic zero the answer is also yes for Gieseker stable Ulrich bundles with respect to an ample and globally generated divisor $H$. Indeed, an Ulrich bundle is slope semistable. A saturated subsheaf of smaller positive rank and equal slope would itself be Ulrich by \cite[Lemma~2.3]{Mo}. It would then have the same reduced Hilbert polynomial as $E$, contrary to Gieseker stability. Thus $E$ is slope stable, and \cite[Theorem~1.2(3)]{Mo} applies.

\begin{remark}[On the proof in \cite{MR}]
\label{rem:gap}
We refer here to the proof of Theorem~3.3 in arXiv:2405.17006v1, the preprint version of \cite[Theorem~1.4]{MR}. Step~(iii) uses the criterion in Theorem~3.2 of that version.

Put $a=m-n$ and let $C\in|aH|$ be a smooth
curve. Condition~(3) of the criterion requires
\[
h^0(X,\mathcal O_X(aH))
\geq h^0(C,E(m)|_C)-r+1.
\]
Write Write $r=\rk E$, $h=H^2$, $c=c_1(E)\cdot H$ and
$\kappa=K_X\cdot H$.

For sufficiently large $n$ and $a$, Serre
vanishing and Riemann--Roch give
\[
h^0(X,\mathcal O_X(aH))
=\frac{ha^2-\kappa a}{2}+\chi(\mathcal O_X).
\]
The restriction sequence gives
\[
h^0(C,E(m)|_C)
=\chi(E(n+a))-\chi(E(n))
=\frac{rh}{2}a^2+
\left(rnh+c-\frac{r\kappa}{2}\right)a.
\]
Consequently,
\begin{align*}
&h^0(X,\mathcal O_X(aH))
-h^0(C,E(m)|_C)+r-1\\
&=\frac{(1-r)h}{2}a^2+
\left(\frac{(r-1)\kappa}{2}-rnh-c\right)a
+\chi(\mathcal O_X)+r-1.
\end{align*}
Choose $n_0$ large enough for the vanishing above and so that
\[
rn_0h+c\ge (r-1)\kappa/2.
\]
Since $h>0$, the coefficient of $a$ is then nonpositive for every $n\ge n_0$. For $r\ge2$ the entire expression is bounded above by
\[
-\frac{(r-1)h}{2}a^2+\chi(\OO_X)+r-1.
\]
This upper bound is independent of $n$ and tends to $-\infty$. Hence one choice of $a_0$ makes the expression negative for every $a\ge a_0$ and every $n\ge n_0$. The numerical condition in step~(iii) therefore fails in this range. It also fails if $-r+1$ is replaced by $+r-1$, which appears later in that step, since this only lowers the expression by $2(r-1)$.

\end{remark}

\begin{remark}[On the proof in \cite{BP}]\label{rem:BP}
Theorem~\ref{thm:main} implies \cite[Theorem~1.1]{BP}. We explain two points in the published proof that need clarification. Equation numbers refer to the published version.
\begin{enumerate}
\item[\textup{(1)}] Fix a curve defined by $s_0$. In the notation of \cite[(2.5), (2.14)]{BP}, we have $s_0K_m(x)\subset F_m(x)$. The argument after \cite[(2.18)]{BP} varies the section defining the curve. It is unclear why $sK_m(x)\subset F_m(x)$ should hold for varying $s$ with the same $K_m(x)$. In our proof, we choose $s_0$ of maximal rank. Lemma~\ref{lem:linear} gives the weaker inclusion $sW\subset F|_x+s_0H^0(X,E(n))$, which suffices for the rank estimate.
\item[\textup{(2)}] Let $\ell=\rk E$ and keep $n$ fixed. Let $r$ be any subsequential limit of $\rk F_m/m^2$. Divide the bounds of \cite[Lemma~2.2]{BP} by $m^2$ and apply Riemann--Roch. The leading coefficients give
\[
\frac{H^2}{2}\le r\le\frac{\ell H^2}{2}.
\]
The interval in \cite[(2.9)]{BP} omits the factor $H^2$. The bounds alone do not prove convergence of the whole sequence.
\end{enumerate}
\end{remark}

\subsection*{Acknowledgements}
The author is supported by a Postdoctoral Fellowship at IISER Berhampur, India, and gratefully acknowledges the institute for its excellent research environment.

\end{document}